\documentclass[10pt,
]{article}
\usepackage[
	a4paper, scale=0.85,
]{geometry}

\usepackage{amsmath}
\usepackage{amsfonts}
\usepackage{amsthm}
\usepackage{amssymb}
\usepackage{latexsym}
\usepackage{fixmath}
\usepackage{mathdots}

\usepackage{array}
\newcolumntype{C}[1]{>{\centering\arraybackslash}p{#1}}
\newcolumntype{R}[1]{>{\raggedleft\arraybackslash}p{#1}}
\newcolumntype{L}[1]{>{\raggedright\arraybackslash}p{#1}}
\usepackage{xcolor}
\usepackage{graphicx}
\usepackage{subfig}
\usepackage{placeins}

\usepackage{siunitx}
\usepackage{tikz}

\usepackage{hyperref}
\hypersetup{colorlinks}  

\usepackage[capitalize]{cleveref}
\crefname{assumption}{assumption}{assumptions}
\Crefname{figure}{Figure}{Figures}
\crefname{equation}{}{}

\usepackage[shortlabels]{enumitem}
\setlist[enumerate,2]{label=(\alph*),ref=\theenumi(\alph*)}
\setlist[enumerate,3]{label=\roman*.,ref=\theenumii\roman*}

\usepackage{algorithm,algorithmic}

\usepackage{multicol}

\usepackage{mathtools}
\providecommand\given{\:\vert\:}
\DeclarePairedDelimiterXPP\set[1]{}{\{}{\}}{}{
\renewcommand\given{\nonscript\:\delimsize\vert\nonscript\:\mathopen{}}
#1}
\DeclarePairedDelimiter\abs{|}{|}
\DeclarePairedDelimiter\N{\|}{\|}
\DeclarePairedDelimiter\inner{\langle}{\rangle}

\def\ol{\overline}
\def\ul{\underline}
\def\wtd{\widetilde}

\def\scs{\scriptstyle}

\def\ii{\mathrm{i}}

\DeclareMathOperator{\diag}{diag}

\DeclareMathOperator{\rank}{rank}

\DeclareMathOperator{\sgn}{sgn}

\DeclareMathOperator{\subspan}{span}

\DeclareMathOperator{\HH}{H}
\DeclareMathOperator{\T}{T}

\newtheorem{theorem}{Theorem}[section]
\newtheorem{lemma}{Lemma}[section]

\theoremstyle{definition}

\newtheorem{example}{Example}[section]

\numberwithin{equation}{section}
\numberwithin{figure}{section}
\numberwithin{table}{section}
\allowdisplaybreaks

\usepackage{comment}
\usepackage[normalem]{ulem}

\usepackage{multirow,bigdelim}
\usepackage{spacingtricks}
\newcommand\clue[2]{\stackrel{\makebox[0pt][c]{\scriptsize #1}}{#2}\;}
\DeclareMathOperator{\nnz}{nnz}
\DeclareMathOperator{\nres}{NRes}
\usepackage{amsbsy}
\newcommand\bs[1]{\boldsymbol{ #1}}
\usepackage{mathrsfs}
\newcommand\op[1]{\mathscr{ #1}}
\usepackage{blkarray}

\title{Flexible fixed-point iterations for continuous-time algebraic Riccati equations 
	in $H^\infty$ control
}

\author{
Zhen-Chen Guo\thanks{School of Mathematical Sciences, Beijing University of Posts and Telecommunications, Beijing 100876, China;
Key Laboratory of Mathematics and Information Networks (Beijing University of Posts and Telecommunications), Ministry of Education, Beijing 100876, China;
\texttt{e-mail: guozhenchen@bupt.edu.cn}. 
Supported in part by NSFC-12571403 and 12371380.
} \and 
Xin Liang\thanks{
Beijing Institute of Mathematical Sciences and Applications, Beijing 101408, China;
\texttt{e-mail: liangxin@bimsa.cn}.
Supported in part by NSFC-12371380.
} 
}

\date{\today}

\begin{document}
\maketitle

\begin{abstract}
	In $H^\infty$ optimal control it is a fundamental task to solve the unique stabilizing solution for continuous-time algebraic Riccati equations with an indefinite quadratic term.
	We derive a shift-involved fixed-point iteration that generates a monotonically nondecreasing sequence converging to the desired solution.
	Based on it, we propose a practical RADI-type method by taking advantage of the sparse and low-rank structures of the problem and employing multiple shifts adapted throughout the iteration.
	Numerical experiments on two large-scale benchmark problems demonstrate that the proposed method is a promising approach and achieves higher accuracy with lower computational cost than the existing methods.
\end{abstract}



\section{Introduction}\label{sec:introduction}
Consider the continuous-time algebraic Riccati equation (CARE)
\begin{equation}\label{eq:care}
	\op R(X):=A^{\T}X +  XA +C^{\T}C - XBJB^{\T}X=0,
\end{equation}
where $A\in \mathbb{R}^{n\times n}$, $C\in \mathbb{R}^{l\times n}$, $B\in \mathbb{R}^{n\times m}$, 
and $J\in \mathbb{R}^{m\times m}$ is a nonsingular symmetric but \emph{indefinite} matrix.
Accordingly, \cref{eq:care} is commonly referred to as a CARE with an indefinite quadratic term, or simply an indefinite CARE.
Such a quadratic matrix equation with additional assumptions frequently occurs in the standard time-invariant $H^{\infty}$ (sub)optimal controller design, known as the disturbance attenuation problem in engineering jargon \cite{zhouDG1995robust,ionescuOW1999generalized,draganMS2013mathematical}.

Whether $J$ is indefinite or not, the solutions to \cref{eq:care} can be characterized in terms of the (graph) invariant subspace of the associated Hamiltonian matrix: 
\begin{equation}\label{eq:linearing}
	\mathcal{H}\begin{bmatrix}
				I \\ X
			\end{bmatrix}=\begin{bmatrix}
			A & -BJB^{\T} \\ -C^{\T}C & -A^{\T}
			\end{bmatrix}\begin{bmatrix}
				I \\ X
			\end{bmatrix}=\begin{bmatrix}
				I \\ X
			\end{bmatrix}(A-BJB^{\T}X).
\end{equation}
Commonly \cref{eq:linearing} is also referred to as the linearization of \cref{eq:care}, and $\mathcal{H}$ is called  its linearizing matrix. 
Among the solutions, the one of primary interest is the so-called stabilizing solution, which corresponds to the graph stabilizing invariant subspace, named after the requirement that the matrix $A-BJB^{\T}X$ is stable,  i.e., the spectra $\lambda(A-BJB^{\T}X)\subset \mathbb{C}_-$,
where $\mathbb{C}_-$ denotes the open left half complex plane.

Without loss of generality, let $J=\begin{bmatrix}
	-I_{m_1} &\\ &\!\! I_{m_2}
\end{bmatrix}$
and partition $B$ accordingly as $B=
\overset{
\begin{matrix}
 \;\scs  m_1 &\scs\;  m_2 \\
\end{matrix}
}{\begin{bmatrix}
\frac{1}{\gamma}B_1 &\!\! B_2 \\
\end{bmatrix}}$ where the parameter $\gamma>0$ serves as the robust bound (or disturbance attenuation level) in $H^\infty$ control.
Under suitable assumptions, the existence and uniqueness of the stabilizing solution to \cref{eq:care} are guaranteed for sufficiently large $\gamma$; see, e.g., \cite[Theorem~10.9.1 and Remark~3.2.9]{ionescuOW1999generalized}, \cite[Theorem~8.2.6]{aboukandilFIJ2003matrix}, and \cite[Theorem~3.5]{hewer1993existence}.

In this paper, we primarily focus on the large-scale sparse setting of \cref{eq:care}, where $m\ll n$, $l\ll n$, and $A$ is sparse. This setting is of particular practical interest and, as will be seen, admits low-rank approximations of the desired solution, making large-scale problems computationally tractable. Nevertheless, the theoretical results developed in this paper also apply to small-scale problems.

The classical CARE (with a positive definite quadratic term), arising from the linear quadratic regulator and $H^2$ controller design, has the same form as \cref{eq:care} except that $J$ is positive definite.
The difference in the definiteness of $J$ leads to substantially different theories and numerical algorithms for the indefinite and classical CAREs.
In contrast to the rich 
collection of numerical methods for the classical CARE (see \cite{
biniIM2012numerical,huangLL2018structurepreserving,bennerBKS2020numerical} and the references therein),
few numerical approaches have been developed for the indefinite CARE.
Numerical methods that do not rely on the definiteness of the quadratic term remain applicable to solve \cref{eq:care}, even if they are designed for the classical CARE, such as
the Schur method \cite{laub1979schur}, the method based on the sign function \cite{roberts1980linear}, and the Newton-type approach \cite{damm2004rational}. 
In addition, an iterative method specifically designed for indefinite CAREs was proposed in \cite{lanzonFA2007iterative,lanzonFAR2008computing}, and is referred to as Riccati iteration in \cite{bennerHW2023lowrank}.
However, it is only suitable for small-scale dense problems.
To the best of our knowledge, the only method specifically developed for large-scale sparse indefinite CAREs is the low-rank variant of Riccati iteration proposed in \cite{bennerHW2023lowrank}.
This method generates a sequence of matrices converging to the stabilizing solution of \cref{eq:care} by truncating the negative definite component of the quadratic term and solving the resulting classical CARE at each iteration.

Taking inspiration from the theoretical results in our previous work for classical CAREs \cite{guoL2023intrinsic} and nonsymmetric algebraic Riccati equations (NAREs) \cite{guoL2026flexible}, we investigate the intrinsic structure of the unique stabilizing solution to \cref{eq:care} with the help of (generalized) Cayley transformation and the fixed-point iteration.
The algebraic structures revealed here provide theoretical insights into the design of efficient numerical algorithms. 
In detail, we employ a flexible (shift-involved) fixed-point iteration, which is originally developed for NAREs \cite{guoL2026flexible}, to solve \cref{eq:care} by exploiting a low-rank formulation of the residual of a special approximation.
This leads to an RADI-type method, which is efficient in solving large-scale problems.

The rest of the paper is organized as follows.
Immediately some notation and the fundamental assumption are introduced.
Then
we study a fixed-point iteration with zero initial in \cref{sec:fixed-point-iteration},
establish its monotonic convergence to the desired stabilizing solution, and derive its convergence rate as well as a Toeplitz-structured analytic form of the desired solution.
In \cref{sec:flexible-fixed-point-iteration} we introduce multiple shifts to accelerate the convergence and form a flexible fixed-point iteration, leading to an RADI-type method by realizing it in a form of defect correction.
Then we discuss implementation aspects to make the proposed method efficient in practice in \cref{sec:implementation-aspects}.
Numerical results demonstrate the efficiency of the proposed method in \cref{sec:numerical-experiments-and-discussions}.
Finally \cref{sec:concluding-remarks} concludes the paper.

\paragraph{Notation}
In the paper, $I_n$, $0_{m\times n}$ and $\bs 1_n$ (or simply $I$, $0$ and $\bs 1$ if the dimension is clear from the
context) respectively are the $n\times n$ identity matrix,  $m\times n$ matrix with each entry zero and $n$-dimensional column vector with all elements one.   
Given a matrix $M$, $M^{\T}, M^{\HH}, \lambda(M), \N{M}$, and $\rho(M)$ are its transpose, conjugate transpose, spectra, spectral norm, and spectral radius respectively.
It is consistent with $\N{x}=\sqrt{x^{\T}x}$ for a vector $x$.
By $M \otimes N$  denote the Kronecker product of the matrices $M$ and $N$.
For $z\in \mathbb{C}$, $\Re(z),\Im(z)$ are its real and imaginary parts respectively;
$\mathbb{C}_-=\set{z\in \mathbb{C}\given \Re(z)<0}$.

Some easy identities are given:
\begin{equation}\label{eq:easy}
	U(I+V^{\T}U)=(I+U^{\T}V)U,\qquad
	U(I+V^{\T}U)^{-1}=(I+U^{\T}V)^{-1}U.
\end{equation}
Here is the Sherman-Morrison-Woodbury formula (SMWF): 
\begin{equation}\label{eq:smwf}
	(M + UDV^{\T})^{-1} = M^{-1} - M^{-1} U (D^{-1} + V^{\T} M^{-1} U)^{-1} V^{\T} M^{-1}.
\end{equation}
The inverse sign in \cref{eq:easy,eq:smwf} indicates its feasibility. Both will be applied occasionally.

For a matrix $M$ with $\lambda(M)\subset \mathbb{R}$, its sign matrix is defined as
\[
	\sgn(M):=\begin{bmatrix}
		-I_{n_-}\\
		& I_{n_+}\\
		&& 0_{n_0\times n_0}
	\end{bmatrix}
\]
where $n_-,n_+,n_0$ are the numbers of its negative, positive, zero eigenvalues, respectively.
For two Hermitian matrices $M,N$, $M\succ N$ ($\succeq,\prec,\preceq$ are similar) means that $M-N$ is positive definite.
The following lemma will be used later.
\begin{lemma}[{\cite[Corollary~2.1]{ionescuW1993tworiccati}}]\label{lm:sgn-equiv}
	Given two Hermitian matrices $J=\begin{bmatrix}
		-I & \\ & I
	\end{bmatrix},R=\begin{bmatrix}
	R_{11} & R_{12} \\ R_{21} & R_{22}
	\end{bmatrix}$ with the same partition,
	if $R_{22}\succ 0,Q\succeq 0$, then
	$\sgn(R+Q)=J$ if and only if $\sgn(I+R^{-1}Q)=I$ and $\sgn(R)=J$.
\end{lemma}

\paragraph{Assumptions}
Throughout the paper, we assume
\begin{enumerate}
	\item [(A1)]  $(A, B_2)$ is stabilizable, namely $A+B_2F$ is stable for some $F\in \mathbb{R}^{m_2\times n}$; and  
	\item [(A2)]
		$(C,A)$ is detectable, namely $(A^{\T},C^{\T})$ is stabilizable. 
\end{enumerate}
A slightly different assumption is 
\begin{enumerate}
	\item [(A2$'$)]
$\rank\left(\begin{bmatrix}
		\ii s I-A \\ -C 
\end{bmatrix}\right)=n$
for any $s\in \mathbb{R}$.
Clearly (A2) $\Rightarrow$ (A2$'$).
\end{enumerate}
In the standard $H^\infty$ control setting, the usual assumptions are (A1) and (A2$'$), which suffice to guarantee the existence and uniqueness of the stabilizing solution to \cref{eq:care}. However, the stronger assumption (A2), which often holds in practical engineering applications, leads to additional desirable algebraic structures and facilitates the convergence analysis of our proposed algorithm. We therefore adopt (A2) throughout this paper.

\section{Fixed-point iteration}\label{sec:fixed-point-iteration}

Similarly as the classical CAREs and NAREs (see, e.g., \cite{chuFL2005structurepreserving,wangWL2012alternatingdirectional}), 
first we apply the generalized Cayley transformation
\[
\op C^{\alpha}(M)=(M+\alpha I)^{-1}(M-\bar{\alpha}I)
\]
to the associated Hamiltonian matrix $\mathcal{H}$ to obtain
\[
	(\mathcal{H}-\bar{\alpha} I)\begin{bmatrix}
		I \\ X 
	\end{bmatrix}=(\mathcal{H}+\alpha I)\begin{bmatrix}
			I \\ X 
		\end{bmatrix}\op C^{\alpha}(A-BJ B^{\T}X ).
\]
After a suitable block elementary row transformation, it leads to
\begin{equation}\label{eq:trans-for-ssf1-EFGH-inverse}
	\begin{bmatrix}
		-E_0 & 0 \\ -H_0 & I
	\end{bmatrix}
	\begin{bmatrix}
		I \\ X 
	\end{bmatrix} 
	=
	\begin{bmatrix}
		I & -G_0 \\ 0 & -E_0^{\HH}
	\end{bmatrix}\begin{bmatrix}
	I \\ X 
	\end{bmatrix}R
	\quad
	\Leftrightarrow
	\quad
	\left\{
	\begin{aligned}
				-E_0&=(I-G_0X)R,\\
				X-H_0&=-E_0^{\HH}XR,
	\end{aligned}
	\right.
\end{equation}
where $R=\op C^{\alpha}(A-BJ B^{\T}X )$ and 
\begin{subequations}\label{eq:initial:care}
	\begin{align}
		\label{eq:initial:care:E}
		E_0&= E(\alpha):=-\left(A_{\alpha}  + BJ B^{\T} 
			A^{-\T}_{\bar{\alpha}}
		C^{\T}C\right)^{-1}
		\left(A_{-\bar{\alpha}} + BJ B^{\T} 
			A^{-\T}_{\bar{\alpha}}
		C^{\T}C\right), 	
		\\
		H_0&= H(\alpha):=-2\Re(\alpha)
		\left(A^{\T}_{\bar{\alpha}} + C^{\T}C A_{\alpha}^{-1} BJ B^{\T}\right)^{-1} C^{\T}C A_{\alpha}^{-1}, \qquad 
		\\
		G_0&= G(\alpha):=2\Re(\alpha)
		\left(A_{\alpha}  + BJ B^{\T} A^{-\T}_{\bar{\alpha}} C^{\T}C\right)^{-1} BJ B^{\T} A^{-\T}_{\bar{\alpha}} 
		,
	\end{align}
\end{subequations}
where $A_{\tau}=A+\tau I$ for $\tau=\pm \alpha, \pm \bar{\alpha}$. 
Furthermore, letting $Y=C A_{\alpha}^{-1} B$, we obtain
\begin{subequations}\label{eq:GH:0}
\begin{gather}
\label{eq:G:0}
	G_0\clue{\cref{eq:easy}}{=}2\Re(\alpha) A_{\alpha}^{-1} B
	( J + Y^{\HH}Y)^{-1}
	B^{\T} A^{-\T}_{\bar{\alpha}}
	= G_0^{\HH},
	\\
		\label{eq:new:H:0}
		H_0\clue{\cref{eq:easy}}{=}
	-2\Re(\alpha) A^{-\T}_{\bar{\alpha}}C^{\T}
	(I + Y J Y^{\HH})^{-1} C A_{\alpha}^{-1}
	= H_0^{\HH},
\end{gather}
\end{subequations}
i.e., $G_0,H_0$ are Hermitian.

The invertibility of involved matrices is guaranteed by choosing a proper $\alpha\in \mathbb{C}_-$ such that 
\begin{equation}\label{eq:nonsingular:assumation}
	\text{
			$A_{\alpha}$, $A_{\alpha}  + BJ B^{\T}A^{-\T}_{\bar{\alpha}}C^{\T}C$
		and $A_{-\alpha} + BJ B^{\T} A^{-\T}_{\alpha}C^{\T}C$	are nonsingular. 
		}
\end{equation}
The nonsingularity of $A_{\alpha}$ and $A_{-\alpha} + BJ B^{\T} A^{-\T}_{\alpha}C^{\T}C$ implies that of $\mathcal{H}+\alpha I$.
Consequently, $E_0$, $\mathcal{H} - \bar{\alpha}I$, $\op C^{\alpha}(A-BJ B^{\T}X )$, and $A_\alpha -BJ B^{\T}X $ are also nonsingular.

Finally, \cref{eq:trans-for-ssf1-EFGH-inverse}
is equivalently reformulated as the following discrete-time algebraic Riccati equation (DARE): 
\begin{equation}\label{eq:dare:care}
	X -H_0=E_0^{\HH}X (I-G_0X )^{-1}E_0,
\end{equation}
where the invertibility of  $I-G_0X $ follows from that of $E_0$.
It is worthwhile to mention that the original CARE \cref{eq:care} and the transformed DARE \cref{eq:dare:care} share the same solution set, whose proof is quite similar to \cite[Lemma~2.1]{guoL2026flexible} and hence omitted.

DARE \cref{eq:dare:care} suggests a fixed-point iteration: 
\begin{equation}\label{eq:fixed:point:dare:care}
	X_{t+1}=\op D(X_t):= E_0^{\HH}X_{t}(I-G_0X_{t})^{-1}E_0 + H_0, \qquad \qquad X_0=0.
\end{equation}
Ideally, the sequence $\set{X_t}$ converges to $X_\star$, the unique stabilizing solution.
By \cite[Theorem~10.9.1 and Remark~3.2.9]{ionescuOW1999generalized}, under (A1) and (A2$'$), $X_\star\succeq 0$.
We first establish that $X_t\to X_-$, the minimal positive semidefinite solution,
and then derive a sufficient condition under which $X_-=X_\star$.

\begin{theorem}\label{lm:positive:definite:kernel:care}
	Given $\alpha\in \mathbb{C}_-$ satisfying \cref{eq:nonsingular:assumation}. 
	\begin{enumerate}
		\item \label{itm:fpi:invertible} For any $0\preceq Z\preceq X_\star $, $\sgn(I-G_0Z)=I$, i.e., all the eigenvalues of $I-G_0Z$ are positive. 
		\item \label{itm:fpi:H>0} $I+YJY^{\HH}\succ 0$, and $H_0\succeq 0$.
		\item \label{itm:fpi:monotonic} If $X_\star \succeq Z_2\succeq Z_1 \succeq 0$, then $\op D(Z_2)\succeq \op D(Z_1)$, i.e., the operator $\op D$ is monotonic with respect to the partial order `` $\succeq$'' on the set of positive semidefinite matrices bounded by $X_\star $ from above.
		\item \label{itm:fpi:converge} The sequence $\set{X_t}$ generated by \cref{eq:fixed:point:dare:care} is well-defined, positive semidefinite, and monotonically nondecreasing. 
			As a result, $X_t\to X_-$, the minimal positive semidefinite solution to \cref{eq:care}.
	\end{enumerate}
\end{theorem}
\begin{proof}
	For \cref{itm:fpi:invertible},
	since $Z\succeq 0$, there exists a square matrix $L_Z$ such that $Z=L_ZL_Z^{\HH}$.
	By \cref{eq:G:0},
	\[
		\lambda\left(I_m-2\Re(\alpha)( J+ Y^{\HH}Y)^{-1}B^{\T}A^{-\T}_{\bar{\alpha}} Z A_{\alpha}^{-1} B\right)\subset \lambda(I_n-G_0Z)=\lambda(I_n-L_Z^{\HH}G_0L_Z)\subset \mathbb{R},
	\]
	and the middle matrix has $n-m$ additional eigenvalues equal to $1$ compared with the first matrix. 
	Hence it suffices to show 
	\begin{equation}\label{eq:lm:positive:definite:kernel:care:pf:1}
	\begin{gathered}[b]
		\sgn\left(I-2\Re(\alpha)( J+ Y^{\HH}Y)^{-1}B^{\T}A^{-\T}_{\bar{\alpha}} Z A_{\alpha}^{-1} B\right)=I
		\\
		\Uparrow{\scs\text{\cref{lm:sgn-equiv}}}
		\\
		\sgn\left( J+ Y^{\HH}Y-2\Re(\alpha)B^{\T}A^{-\T}_{\bar{\alpha}} Z A_{\alpha}^{-1} B\right)=J.
	\end{gathered}	
	\end{equation}
	Since $X_\star  BJB^{\T}X_\star =C^{\T}C+ A^{\T}X_\star  + X_\star  A = C^{\T}C+ A_{\bar{\alpha}}^{\T}X_\star  + X_\star  A_\alpha-2\Re(\alpha)X_\star $,
	\begin{equation}\label{eq:lm:positive:definite:kernel:care:pf:2}
		\begin{aligned}[b]
		J&\preceq 
		 J+Y^{\HH}Y-2\Re(\alpha)B^{\T}A^{-\T}_{\bar{\alpha}} Z A_{\alpha}^{-1} B
		 \\&\preceq 
		 J+Y^{\HH}Y-2\Re(\alpha)B^{\T}A^{-\T}_{\bar{\alpha}} X_\star  A_{\alpha}^{-1} B
		\\&= J+B^{\T}A^{-\T}_{\bar{\alpha}}(C^{\T}C - 2\Re(\alpha)X_\star )A_{\alpha}^{-1}B
		\\&= J+B^{\T}A^{-\T}_{\bar{\alpha}}(X_\star  BJB^{\T}X_\star -A_{\bar{\alpha}}^{\T}X_\star  - X_\star  A_\alpha)A_{\alpha}^{-1}B
		\\ &=(I-JB^{\T}X_\star  A_{\alpha}^{-1} B)^{\HH}J (I-JB^{\T}X_\star  A_{\alpha}^{-1} B). 
	\end{aligned}
	\end{equation}
	Since for any square matrix $M$ the positive (or negative) index of inertia of $M^{\HH}JM$ is no larger than that of $J$,
	the sign matrix of the last term in \cref{eq:lm:positive:definite:kernel:care:pf:2} has to be $J$.
	Therefore, \cref{eq:lm:positive:definite:kernel:care:pf:2} implies \cref{eq:lm:positive:definite:kernel:care:pf:1} for $0\preceq Z\preceq X_\star $.

For \cref{itm:fpi:H>0},
setting $Z=0$ in \cref{eq:lm:positive:definite:kernel:care:pf:1} gives $\sgn(J+Y^{\HH}Y)=J$ and hence $I=\sgn(I+JY^{\HH}Y)=\sgn(I+YJY^{\HH})$.
By \cref{eq:new:H:0}, $H_0\succeq 0$.

	For \cref{itm:fpi:monotonic},
if $Z_1 \succ 0$,  then $0\prec Z_2^{-1}-G_0\preceq Z_1^{-1}-G_0$, because
$\sgn(I-G_0Z)=\sgn(I-L_Z^{\HH}G_0L_Z)=\sgn(L_Z^{-\HH}L_Z^{-1}-G_0)=\sgn(Z^{-1}-G_0)$ for any $Z=L_ZL_Z^{\HH}\succ0$.
Hence
$Z_2(I-G_0Z_2)^{-1} = (Z_2^{-1}-G_0)^{-1} \succeq (Z_1^{-1}-G_0)^{-1}=Z_1(I-G_0Z_1)^{-1} \succ 0$, which further demonstrates that $\op D(Z_2)\succeq \op D(Z_1)$. 
Otherwise,  $Z_1$ is singular, then $Z_1+\varepsilon I \succ 0$ for any arbitrary $\varepsilon>0$. 
Since $\sgn(I-G_0Z_1)=\sgn(I-G_0Z_2)=I$, then for any sufficiently small $\varepsilon>0$, still $\sgn(I-G_0(Z_1+\varepsilon I))=\sgn(I-G_0(Z_2+\varepsilon I))=I$.
Thus, $\op D(Z_2+\varepsilon I)\succeq \op D(Z_1+\varepsilon I)$.
Taking the limit as $\varepsilon\to0$ yields the result.

For \cref{itm:fpi:converge},
note that $X_1=H_0\succeq 0$.
By \cref{itm:fpi:invertible}, $\sgn(I-G_0X_1)=I$, so $I-G_0X_1$ is nonsingular and $X_2$ is well-defined.
Furthermore, by \cref{itm:fpi:monotonic}, $X_\star =\op D(X_\star )\succeq X_2 =\op D(X_1)\succeq X_1=\op D(X_0)\succeq 0$.
Repeating this argument gives the main result.
Since the sequence is bounded by $X_\star $ from above,
$X_t\to X_\infty$ for some $0\preceq X_\infty\preceq X_\star $.
Note that the discussion above applies not only to the stabilizing solution but also to any arbitrary positive semidefinite solution, including $X_\infty$.
Hence 
$X_\infty=X_-$, the minimal one.
\end{proof}

When $X_-=X_\star$? 
For the classical CARE, assumption (A2) is commonly imposed to ensure the uniqueness of the positive semidefinite solution, and hence $X_\star=X_-$. We next show that the same conclusion holds for the indefinite CARE.

CARE \cref{eq:care} is naturally associated with its \emph{dual} CARE:
\begin{equation}\label{eq:care:dual}
	A(-Y) +  (-Y)A^{\T} +BJB^{\T} - (-Y)C^{\T}C(-Y)=0,
\end{equation}
according to
\[
		\begin{bmatrix}
		A & -BJB^{\T} \\ -C^{\T}C & -A^{\T}
		\end{bmatrix}\begin{bmatrix}
		I & Y\\ X & I
		\end{bmatrix}
		=\begin{bmatrix}
		I & Y\\ X & I
		\end{bmatrix}\begin{bmatrix}
		A-BJB^{\T}X & \\ & -(A^{\T}+C^{\T}CY)
		\end{bmatrix}.
\]
By \cite[Theorem~5]{molinari1973stabilizing}, 
(A1) and (A2) guarantee that
\cref{eq:care:dual} has a stabilizing solution $-Y_\star$ such that $A^{\T}-C^{\T}C(-Y_\star)$ is stable.
Moreover, $-Y_\star$ is the maximal symmetric solution by \cite[Theorem~13.11]{zhouDG1995robust}.
As a result, $\lambda(A-BJB^{\T}X_\star)\subset \mathbb{C}_-,\lambda(A^{\T}+CC^{\T}Y_\star)\subset \mathbb{C}_-$ and $\lambda(A-BJB^{\T}X_\star)\cup\lambda(-A^{\T}-CC^{\T}Y_\star)=\lambda(\mathcal{H})$, 
which guarantees $\begin{bmatrix}
		I & Y_\star\\ X_\star & I
\end{bmatrix}$ is nonsingular, so are $I-X_\star Y_\star$ and $I-Y_\star X_\star$.

Similar as NAREs \cite{guoL2026flexible}, it is easy to observe that the fixed point iteration \cref{eq:fixed:point:dare:care} is equivalent to 
\begin{equation}\label{eq:transition-of-H}
	\begin{bmatrix}
			-{E}_0 & 0 \\ -H_0 & I
		\end{bmatrix}
		\begin{bmatrix}
			I \\ X_{t+1}
		\end{bmatrix}
		=
		\begin{bmatrix}
			I & -G_0 \\ 0 & -{E}_0^{\HH}
			\end{bmatrix}\begin{bmatrix}
			I \\ X_t
		\end{bmatrix}R_t
		\quad\Leftrightarrow \quad
		\begin{bmatrix}
			I \\ X_{t+1}
		\end{bmatrix}
		=
		\op C^{\alpha}(\mathcal{H})^{-1}\begin{bmatrix}
			I \\ X_t
		\end{bmatrix}R_t,
\end{equation}
where $
R_t=-(I-G_0X_t)^{-1}E_0$.
Therefore, the fixed point iteration \cref{eq:fixed:point:dare:care} can be viewed as a power iteration applied to $\op C^{\alpha}(\mathcal{H})^{-1}$ with the initial 
\[
	\begin{bmatrix}
	I \\ X_0
\end{bmatrix}=\begin{bmatrix}
	I \\ 0
\end{bmatrix}=\begin{bmatrix}
		I & Y_\star \\ X_\star & I
	\end{bmatrix}\begin{bmatrix}
	(I-Y_\star X_\star)^{-1}\\
	-X_\star(I-Y_\star X_\star)^{-1}
	\end{bmatrix},
\]
and $R_t$ serves essentially as a normalization factor.
Since $\alpha\in \mathbb{C}_-$,
\begin{equation}\label{eq:assumption:valid-inv}
	\abs{\op C^{\alpha}(\lambda_i)^{-1}}>1>\abs{\op C^{\alpha}(\lambda_j)^{-1}},\qquad \lambda_i\in \lambda(\mathcal{H})\cap\mathbb{C}_-,\lambda_j\in \lambda(\mathcal{H})\setminus\mathbb{C}_-.
\end{equation}
Thus the power iteration converges to the stabilizing invariant subspace, or equivalently, $X_t\to X_\star$.
As a by-product, $X_\star=X_-$.

Let
\begin{align*}
	R_\star=-(I - G_0X_\star )^{-1} E_0&=\op C^{\alpha}(A - BJB^{\T}X_\star ),
	\\
	S_\star=-(I-H_0Y_\star)^{-1}E_0^{\HH}&=\op C^{\alpha}(-A^{\T}-C^{\T}CY_\star)^{-1}.
\end{align*}
The convergence rate depends on certain spectral gap of $\op C^\alpha(\mathcal{H})^{-1}$, which can be expressed as
\[
	\rho(R_\star)\rho(S_\star)=
	\frac{\max_{\lambda\in \lambda(\mathcal{H})\setminus \mathbb{C}_-}\abs{\op C^{\alpha}(\lambda)}^{-1}}{\min_{\lambda\in \lambda(\mathcal{H})\cap \mathbb{C}_-}\abs{\op C^{\alpha}(\lambda)}^{-1}}
	<1.
\]

\Cref{thm:convengence:rate} presents a detailed form of the error between $X_\star $ and $X_t$.
The proof is omitted due to its similarity with \cite[Theorem~2.2]{guoL2026flexible}.
\begin{theorem}\label{thm:convengence:rate}
	For $\alpha\in \mathbb{C}_-$ satisfying \cref{eq:nonsingular:assumation},
	the term of the sequence $\set{X_t}$ generated by
	\cref{eq:fixed:point:dare:care} are
	\[
		X_t= X_\star - (I-X_tY_\star)S_\star ^tX_\star R_\star ^t,
	\]
	where $I-X_tY_\star$ is nonsingular for each $t$.
	As a result, the convergence is linear, and $\lim\limits_{t\to\infty}\left( \frac{\N{X_t-X_\star}}{\N{X_\star}} \right)^{1/t}\le \rho(R_\star )\rho(S_\star )<1$.
\end{theorem}

Analogously to the results for DAREs, CAREs and NAREs \cite{guoL2023intrinsic,guoL2026flexible},
$X_t$ also exhibits a Toeplitz structure as revealed in \cref{thm:convergence:fixed:point:care}, 
which is consistent with the fact that an indefinite CARE can be regarded as a special NARE.

\begin{theorem}\label{thm:convergence:fixed:point:care}
	Write $\wtd A=\op C^{\alpha}(A)$,
$\wtd C = \sqrt{-2\Re(\alpha)} C A_{\alpha}^{-1}$,
$\wtd B = \sqrt{-2\Re(\alpha)} A_{\alpha}^{-1}B$, and $T_1=Y$,
\begin{equation}\label{eq:V:t:T:t}
	V_t=\begin{bmatrix}
\wtd C  \\ \wtd C \wtd A 
\\ \wtd C \wtd A^2\\ \vdots \\
\wtd C \wtd A^{t-1}
	\end{bmatrix}, \qquad T_t=\begin{bmatrix}
	Y & \\ 
	\wtd C \wtd B & Y \\
	\wtd C \wtd A \wtd B & \wtd C \wtd B & Y \\
	\vdots            & \ddots    & \ddots & \ddots \\ 
	\wtd C \wtd A^{t-2} \wtd B &\wtd C \wtd A^{t-3}\wtd B & \cdots & \wtd C \wtd B & Y
	\end{bmatrix}. 
\end{equation}
	For $\alpha\in \mathbb{C}_-$ satisfying \cref{eq:nonsingular:assumation},
	the term of the sequence $\set{X_t}$ generated by
	\cref{eq:fixed:point:dare:care} has the representation
	\begin{equation}\label{eq:fpi:Toeplitz}
		X_t=V_t^{\HH}\left(I + T_t (I_t \otimes J) T_t^{\HH}\right)^{-1}V_t\succeq0,
	\end{equation}
	in which $I + T_t (I_t \otimes J) T_t^{\HH}\succ 0$.

		As a result of \cref{thm:convengence:rate},
		the unique stabilizing solution $X_{\star}$ admits a Toeplitz-structured analytic form: $X_{\star}=\op V^{\HH}\left(I + \op T \op J \op T^{\HH}\right)^{-1} \op V$, 
		where 
	\begin{align*}
		\op V=\begin{bmatrix}
\wtd C  \\ \wtd C \wtd A 
\\ \wtd C \wtd A^2\\
 \wtd C \wtd A^3
\\\vdots 
	\end{bmatrix}, \quad \op T=\begin{bmatrix}
	Y & \\ 
	\wtd C \wtd B & Y \\
	\wtd C \wtd A \wtd B & \wtd C \wtd B & Y \\
	\wtd C \wtd A^2 \wtd B &
\wtd C\wtd A \wtd B & \wtd C \wtd B & Y \\
\vdots   &\ddots         & \ddots    & \ddots & \ddots \\ 
	\end{bmatrix}, \quad \op J=\begin{bmatrix}
	J \\&J \\ &  & J\\ & &  & J\\ &&&&\ddots
	\end{bmatrix}. 
\end{align*}	
\end{theorem}
\begin{proof}
	The main difference between this theorem and \cite[Theorem~2.3]{guoL2026flexible} lies in the definiteness of $X_t$ and $I + T_t (I_t \otimes J) T_t^{\HH}=:M_t$.
	So here we only need to show $M_t\succ 0$ for each $t$.

	By \cref{itm:fpi:H>0} of \cref{lm:positive:definite:kernel:care} we already know that $M_1=I+YJY^{\HH}\succ0$. 
	Suppose 
	$M_t\succ 0$, and consider $M_{t+1}$.
	By \cref{itm:fpi:invertible} of \cref{lm:positive:definite:kernel:care},
	\[
	I_n =\sgn(I_n-G_0X_t)
	=\sgn\left( I_n - G_0 V_t^{\HH}M_t^{-1}V_t \right)
	,
	\]
	which is equivalently to 
\[
	I_{tl}= \sgn\left( I_{tl} - M_t^{-1/2}V_tG_0 V_t^{\HH}M_t^{-1/2} \right)
	= \sgn\left( M_t- V_tG_0 V_t^{\HH} \right)
	. 
\]
Thus
\begin{align*}
	M_{t+1}
	&=
	I + \begin{bmatrix}
			Y & \\ V_t \wtd B & T_t
			\end{bmatrix}\begin{bmatrix}
			J & \\ &I_t\otimes J
			\end{bmatrix}  \begin{bmatrix}
			Y^{\HH} & \wtd B^{\HH} V_t^{\HH} \\ & T_t^{\HH}
	\end{bmatrix}
	\\
	&= 
	\begin{bmatrix}
		I + YJY^{\HH} & Y J \wtd B^{\HH} V_t^{\HH}
		\\
		V_t \wtd B J Y^{\HH} & M_t+ V_t \wtd BJ\wtd B^{\HH} V_t^{\HH}
	\end{bmatrix}
	\\
	&=
 \begin{bmatrix}
		I & 0 \\ N_t & I
	\end{bmatrix}
	\begin{bmatrix}
		I+YJY^{\HH} & \\ & M_t- V_t G_0 V_t^{\HH}	
	\end{bmatrix}
	 \begin{bmatrix}
		I & N_t^{\HH}\\ 0 & I
	\end{bmatrix}
	\succ 0,
\end{align*}
	where the last equality follows by observing $G_0= -\wtd B(J+Y^{\HH}Y)^{-1}\wtd B^{\HH}$ by \cref{eq:G:0}, and defining $N_t=V_t \wtd B(J+Y^{\HH}Y)^{-1}Y^{\HH}$.
	This completes the proof.
\end{proof}

\section{Flexible fixed-point iteration}\label{sec:flexible-fixed-point-iteration}

As is well known, the fixed-point iteration may converge slowly and the convergence rate depends critically on the choice of shift $\alpha$.
To accelerate the convergence, we apply the Flexible Fixed-Point Iteration (FFPI) \cite{guoL2026flexible} to solve CARE \cref{eq:care} or its equivalent DARE \cref{eq:dare:care}, using a sequence of multiple shifts. More precisely,
the FFPI has the following form:
\begin{equation}\label{eq:flexible:fixed:point:dare:care}
	X_{t+1}=\op D_t(X_t) :=E_t^{\HH}X_t(I-G_tX_t)^{-1}E_t+H_t, \qquad \qquad X_0=0, 
\end{equation}
where $E_t=E(\alpha_t)$, $G_t=G(\alpha_t)$ and $H_t=H(\alpha_t)$, defined as in \cref{eq:initial:care}. 
Here, the shift $\alpha_t\in \mathbb{C}_-$ is allowed to vary step by step.

The results parallel to \cref{lm:positive:definite:kernel:care,thm:convengence:rate,thm:convergence:fixed:point:care} are summarized in \cref{thm:flexible:fixed:point:dare:care},
in which the following notation are used for scalars and square matrices
with the convention $\prod_{l=1}^0(*)=1$: 
		\begin{gather*}
			\op C^{\alpha}_{i,j}(\lambda)
			=\prod_{l=1}^j\frac{\lambda-\ol{\alpha_{i-l}}}{\lambda+\alpha_{i-l}},\quad
		\ol{\op C}^{\alpha}_{i,j}(\lambda)=\frac{\op C^{\alpha}_{i,j}(\lambda)}{\lambda+\alpha_{i-j-1}},
		\\
	\op V^{\alpha}_t(\lambda)= \begin{bmatrix}
		\ol{\op C}^{\alpha}_{t,0}(\lambda) \\  \ol{\op C}^{\alpha}_{t,1}(\lambda) \\ \vdots \\  \ol{\op C}^{\alpha}_{t,t-1}(\lambda)
	\end{bmatrix}, 
	\quad
	\op T^{\alpha}_t(\lambda)=
	\begin{bmatrix}
		-\frac{\ol{\op C}^{\alpha}_{t,0}(\lambda)}{2\Re(\alpha_{t-1})}                  &         &         &     \\
		\frac{\ol{\op C}^{\alpha}_{t-1,0}(\lambda)}{\alpha_{t-1}+\lambda}             & \ddots  &         &     \\
		\vdots               & \ddots  & -\frac{\ol{\op C}^{\alpha}_{2,0}(\lambda)}{2\Re(\alpha_1)}     &     \\
		\frac{\ol{\op C}^{\alpha}_{t-1,t-2}(\lambda)}{\alpha_{t-1}+\lambda} & \cdots  & \frac{\ol{\op C}^{\alpha}_{1,0}(\lambda)}{\alpha_1+\lambda}  & -\frac{\ol{\op C}^{\alpha}_{1,0}(\lambda)}{2\Re(\alpha_0)}\\
	\end{bmatrix}.
		\end{gather*}
		Note that the form of $\op V^{\alpha}_t(\lambda)$ already appears in \cite{linS2015new}.
\begin{theorem}\label{thm:flexible:fixed:point:dare:care}
	Given $\alpha_t\in \mathbb{C}_-$ satisfy \cref{eq:nonsingular:assumation} for $t=0,1,\dots$.
	\begin{enumerate}
		\item \label{itm:ffpi:converge} The sequence $\set{X_t}$ generated by \cref{eq:flexible:fixed:point:dare:care} is well-defined, monotonically nondecreasing, and bounded by $X_\star$ from above. 
		\item  \label{itm:ffpi:error}
			The error between $X_{\star}$ and $X_t$ admits the explicit form 
			\[
				X_t= X_\star - (I-X_tY_\star)\op C^\alpha_{t,t}\left(-A^{\T}-C^{\T}CX_\star\right)^{-1}X_\star\op C^\alpha_{t,t}\left(A-BJB^{\T}X_\star\right).
			\]
		\item \label{itm:ffpi:Toeplitz}
			The sequence $\set{X_t}$ admits the form
			\begin{equation}\label{eq:flexible:fixed:point:X:t}
				X_t=V_t^{\HH}\left(I + T_t(I_t\otimes J) T_t^{\HH}\right)^{-1}V_t,
			\end{equation}
			where
			\begin{subequations}\label{eq:ffpi:VTOmega}
				\begin{align}
					\label{eq:flexible:fixed:point:V:T}
					V_t=\left( \Omega_t \otimes C\right)  	\op V^{\alpha}_t(A),
					\quad T_t=\left( \Omega_t \otimes C\right) \op T^{\alpha}_t(A) \left( \Omega_t \otimes B\right),
					\\
					\label{eq:Omega-J}
					\Omega_t = \diag\left(\sqrt{-2\Re(\alpha_{t-1})}, \cdots, \sqrt{-2\Re(\alpha_1)}, \sqrt{-2\Re(\alpha_0)}\right). 
				\end{align}
			\end{subequations}
	\end{enumerate}
\end{theorem}
\begin{proof}
Since $X_{\star}=\op D_t(X_{\star})$ for any arbitrary $t\ge 0$, 
by \cref{itm:fpi:monotonic} of \cref{lm:positive:definite:kernel:care},
$X_0=0\preceq X_\star$ implies $0\preceq H(\alpha_0)= X_1=\op D_1(X_0)\preceq \op D_1(X_\star)=X_\star$.
Then, by \cref{itm:fpi:invertible} of \cref{lm:positive:definite:kernel:care}, $I-G_1X_1$ is nonsingular, or equivalently, $X_2$ is well-defined.
Continuing in this way, we obtain $X_{\star}=\op D_1(X_{\star}) \succeq X_2=\op D_1(X_1) \succeq X_1=\op D_1(0) \succeq 0$.
Repeating this argument establishes \cref{itm:ffpi:converge}.

The proofs of \cref{itm:ffpi:error,itm:ffpi:Toeplitz} follow from straightforward but lengthy calculations, analogous to those in \cref{sec:fixed-point-iteration}.
\end{proof}

\Cref{thm:flexible:fixed:point:dare:care} does not provide a conclusion on whether $\set{X_t}$ in \cref{eq:flexible:fixed:point:dare:care} (or equivalently \cref{eq:flexible:fixed:point:X:t}) converges to the desired unique stabilizing solution $X_{\star}$.
Note that
$ 
	\begin{bmatrix}
		I \\ X_t
	\end{bmatrix}
	=\op C^{\alpha}_{t,t}(\mathcal{H})^{-1}
	\begin{bmatrix}
	I \\ X_0
\end{bmatrix}K_t
,
$ 
where $K_t=R_0R_1\cdots R_{t-1}$ is a nonsingular normalization factor with $R_k=-(I-G_kX_k)^{-1}E_k$ for $k=0, 1, \cdots, t-1$.
The convergence rate still relies on the spectral separation between stabilizing and anti-stabilizing eigenvalues, namely 
\[
	\kappa_t:=\frac{\max_{\lambda\in \lambda(\mathcal{H})\setminus \mathbb{C}_-}\abs{\op C^{\alpha}_{t,t}(\lambda)}^{-1}}{\min_{\lambda\in \lambda(\mathcal{H})\cap \mathbb{C}_-}\abs{\op C^{\alpha}_{t,t}(\lambda)}^{-1}},
\]
which is hoped to be minimized in order to achieve faster convergence.

Due to the symmetry of the spectra of real Hamiltonian matrices, i.e., $\lambda\in \mathcal{H}\Rightarrow -\lambda, \pm\bar{\lambda}\in \mathcal{H}$,
clearly $\lambda(\mathcal{H})\setminus \mathbb{C}_-=\set{-\bar{\lambda}\given\lambda\in \lambda(\mathcal{H})\cap \mathbb{C}_-}$.
By $\op C^\alpha(-\bar{\lambda})^{-1}=\ol{\op C^{{\alpha}}({\lambda})}$,
the search for optimal shifts is reduced to
a constrained rational uniform approximation problem:
\[
	\min_{\op C^\alpha_{t,t}}\kappa_t=\frac{\max_{\lambda\in \lambda(\mathcal{H})\cap \mathbb{C}_-}\abs*{\ol{\op C^{\alpha}_{t,t}(\lambda)}}\hphantom{{}^{-1}}}{\min_{\lambda\in \lambda(\mathcal{H})\cap \mathbb{C}_-}\abs{\op C^{\alpha}_{t,t}(\lambda)}^{-1}}
	=\min_{\op C^\alpha_{t,t}}\max_{\lambda\in \lambda(\mathcal{H})\cap \mathbb{C}_-}\abs{{\op C^{\alpha}_{t,t}(\lambda)}}^2.
\]
However, in practice an empirical shift selection strategy is still needed for two reasons: 
1) the spectra $\lambda(\mathcal{H})$ cannot be known in advance; and
2) there is no easy available method to solve the approximation problem.

\bigskip\noindent
The FFPI can be implemented in a form of defect correction, which would be very useful in finite precision calculation.

Suppose that $\wtd X^{\HH}=\wtd X$ is an approximate solution to CARE \cref{eq:care}.  
Then the error $\Delta=X_{\star}-\wtd X$ satisfies
\begin{align}\nonumber
	0&=A^{\T}(\wtd X+ \Delta) + (\wtd X + \Delta)A - (\wtd X + \Delta)BJ B^{\T}(\wtd X + \Delta) +C^{\T}C 
	\\&= (A^{\T}-\wtd X BJ B^{\T})\Delta +	\Delta(A-BJ B^{\T}\wtd X) - \Delta BJ B^{\T} \Delta +\op R(\wtd X),
\label{eq:incorp:care}
\end{align}
i.e., $\Delta$ is a solution to a new CARE.
Since
	\begin{equation}\label{eq:H:H:wtd:X}
		\mathcal{H}_{\wtd X} = \begin{bmatrix}
		A-BJ B^{\T}\wtd X & -BJ B^{\T} \\
		-\op R(\wtd X) & -(A^{\T}-\wtd X BJ B^{\T})
	\end{bmatrix} = \begin{bmatrix}
	I & 0 \\ \wtd X & I
	\end{bmatrix}^{-1}\mathcal{H} \begin{bmatrix}
	I & 0 \\ \wtd X & I
	\end{bmatrix},
	\end{equation}
the eigenvalue distribution is preserved under the similar transformation.
Hence \cref{eq:incorp:care} admits a unique stabilizing solution $\Delta_\star$.
Moreover, $\lambda(A-BJ BX_{\star}) \subset \mathbb{C}_{-}$ if and only if $\lambda(A - BJ B^{\T}\wtd X -BJ B^{\T}\Delta) \subset \mathbb{C}_{-}$, leading to $\Delta = \Delta_{\star}$.  

At the same time, \cref{eq:incorp:care} is of the same form as \cref{eq:care} as long as $\op R(\wtd X)\succeq 0$.
This is true for $\wtd X$'s in the sequence $\set{X_t}$ generated by \cref{eq:flexible:fixed:point:dare:care} (or equivalently \cref{eq:flexible:fixed:point:X:t}).

\begin{theorem}\label{thm:low:rank:factorization}
	For $X_t$ in \cref{eq:flexible:fixed:point:X:t}, the residual $\op R(X_t)$ admits a low-rank factorization: $\op R(X_t)=C_t^{\HH} C_t\succeq 0$, where 
	\begin{equation}\label{eq:C:t}
		C_0=C, \qquad \qquad  C_t =C+  (\bs 1^{\T} \Omega_t \otimes I) \left(I+T_t(I\otimes J)T_t^{\HH}\right)^{-1}V_t,
	\end{equation}
	where $V_t,T_t,\Omega_t$ are as in \cref{eq:ffpi:VTOmega}.
\end{theorem}
The proof is essentially the same as \cite[Theorem~3.2]{guoL2026flexible} and hence omitted.

This factorization activates the usage of defect correction.
In detail, $\Delta_{t;\star}=X_\star-X_t$ is the stabilizing solution to the following CARE 
of the same form as \cref{eq:care}:
\begin{equation}\label{eq:incorp:care:X:t}
	A_t^{\T}\Delta+\Delta A_t - \Delta BJ  B^{\T} \Delta + C_t^{\HH}C_t=0,
\end{equation}
where $A_t=A-BJ B^{\T} X_t$.

On the other hand, the defect correction does not change the sequence generated by the FFPI. 
\begin{theorem}\label{thm:equivlence:ffp:defect:correction}
	Given the shifts $\alpha_t\in \mathbb{C}_-$ satisfying \cref{eq:nonsingular:assumation} for $t=0,1,\dots$.
	For any $t$, if the sequence $\set{X_t}$ is generated by applying \cref{eq:flexible:fixed:point:dare:care} to \cref{eq:care}, and the sequence $\set{\Delta_{t;s}}$ is generated by applying the same iteration to \cref{eq:incorp:care:X:t}
			with the shift sequence $\alpha_t,\alpha_{t+1},\dots$,
			then $X_{t+s}=X_t+\Delta_{t;s}$.
\end{theorem}

\begin{proof}
According to \cref{eq:transition-of-H}, for normalization factors $\Theta_s,K_s$,
\begin{align*}
		\begin{bmatrix}
			I \\ \Delta_{t;s} 
		\end{bmatrix}
		&=\op C^{\alpha_{t+s-1}}(\mathcal{H}_{X_t})^{-1}\dotsm\op C^{\alpha_t}(\mathcal{H}_{X_t})^{-1}
		\begin{bmatrix}
			I \\ 0
		\end{bmatrix} \Theta_s
\\ &\clue{\cref{eq:H:H:wtd:X}}{=} 
		\begin{bmatrix}
	I & 0 \\ X_t & I
	\end{bmatrix}^{-1}\op C^{\alpha_{t+s-1}}(\mathcal{H})^{-1}\dotsm\op C^{\alpha_t}(\mathcal{H})^{-1}\begin{bmatrix}
	I & 0 \\ X_t & I
	\end{bmatrix}
		\begin{bmatrix}
			I \\ 0
		\end{bmatrix} \Theta_s
\\ &= \begin{bmatrix}
	I & 0 \\ -X_t & I
	\end{bmatrix}\op C^{\alpha_{t+s-1}}(\mathcal{H})^{-1}\dotsm\op C^{\alpha_t}(\mathcal{H})^{-1}\begin{bmatrix}
	I \\ X_t
	\end{bmatrix}
		 \Theta_s
\\ &= \begin{bmatrix}
	I & 0 \\ -X_t & I
	\end{bmatrix}\begin{bmatrix}
	I \\ X_{t+s}
\end{bmatrix}K_{s}
		 \Theta_s
\\ &=  \begin{bmatrix}
	I \\ X_{t+s}-X_t
\end{bmatrix}K_{s}
		 \Theta_s
		,
\end{align*}
which gives $\Delta_{t;s}=X_{t+s}-X_t$.
\end{proof}

Implementing the FFPI in a form of defect correction or iterative refinement
leads to an RADI-type method for \cref{eq:care},
named after its analogy with the RADI method designed for the classical CARE \cite{bennerBKS2018radi}.

The framework is given as follows, based on \cref{thm:equivlence:ffp:defect:correction} with $s=1$.
A larger $s$ can also be used.

Initialize $A_0 = A,  X_0 = 0, C_0 = C$. For $t=0,1,\dots$, with the chosen proper shifts $\alpha_t\in \mathbb{C}_-$, perform the iterations: 
\begin{enumerate}[label={P\arabic*.}]
	\item \cref{eq:V:t:T:t} or \cref{eq:ffpi:VTOmega}: $A_{t,\alpha_t}=A_t+ \alpha_t I$,
		$V_{t;1}=C_t A_{t,\alpha_t}^{-1}$,
	$T_{t;1}= V_{t;1} B$.
\item \cref{eq:flexible:fixed:point:X:t}:
		$\Upsilon_{t;1}=\frac{1}{-2\Re(\alpha_t)}(I+T_{t;1} J T_{t;1}^{\HH})$,
	$\Delta_{t;1} = V_{t;1}^{\HH} \Upsilon_{t;1}^{-1} V_{t;1}$.
	\item \cref{thm:equivlence:ffp:defect:correction}: $X_{t+1}=  X_t+\Delta_{t;1}$.
	\item \cref{eq:C:t}: $C_{t+1}= C_t + \Upsilon_{t;1}^{-1} V_{t;1}$.
	\item \cref{eq:incorp:care:X:t}: $A_{t+1}=  A_t- B J B^{\T}\Delta_{t;1}$.
\end{enumerate}
Besides, $\Upsilon_{t;1}\succ0$ by \cref{itm:fpi:H>0} of \cref{lm:positive:definite:kernel:care}.

\section{Implementation aspects}\label{sec:implementation-aspects}

\paragraph{Implicit update of the sparse matrix}\label{sssec:solving-linear-systems}
The update of $A_t$ in Step P5 probably destroy the sparsity of $A$, resulting in significant storage increasing, not to mention time consuming.
Hence, to reduce both storage and computational costs, it is necessary to avoid updating $A_t$ explicitly during the computation process.

Instead, we only record the cumulative change in $A_t$ by $A_t=A_0-BJB^{\T}\Delta_{t-1;1}-\dots-BJB^{\T}\Delta_{0;1}=A+BF_t$,
where
\[
	F_t
	=-JB^{\T}\sum_{k=0}^{t-1}\Delta_{k;1}
	=-JB^{\T}\sum_{k=0}^{t-1}V_{k;1}^{\HH} \Upsilon_{k;1}^{-1} V_{k;1}
	=-J\sum_{k=0}^{t-1}T_{k;1}^{\HH} \Upsilon_{k;1}^{-1} V_{k;1}
	,\quad
F_0=0,
\]
as long as there exists a way to obtain $V_{t;1}$ through $A_0$ and $F_t$ rather than $A_t$.

Write $A_{0,\alpha_t} = A + \alpha_t I$.
Since $BF_t$ is a low-rank term,
the Sherman-Morrison-Woodbury formula \cref{eq:smwf} helps us derive
\begin{subequations}\label{eq:TV-in-SMWF}
\begin{align}
	T_{t;1}=C_t A_{t,\alpha_t}^{-1} B
	=C_t(A_{0,\alpha_t}+ B F_t)^{-1}B\;
	&\clue{\cref{eq:easy}}{=} 
	\ul{C_t A_{0,\alpha_t}^{-1}}B (I+\ul{F_tA_{0,\alpha_t}^{-1}}B)^{-1}, 
	\\
	V_{t;1}=C_t A_{t,\alpha_t}^{-1}\hphantom{B}
	= C_t (A_{0,\alpha_t}+ B F_t)^{-1}\hphantom{B}\;
	 &\clue{\cref{eq:smwf}}{=} 
	\ul{C_t A_{0,\alpha_t}^{-1}}-T_{t;1} \ul{F_t A_{0,\alpha_t}^{-1}},
\end{align}
\end{subequations}
whose main computational cost lies in $\begin{bmatrix}
	C_t \\ F_t
\end{bmatrix}A_{0,\alpha_t}^{-1}$ by solving linear equations.

It is worth emphasizing that as a by-product, the cumulative term $F_t$ is actually an approximation to the state feedback control, which is useful in its own right.

\paragraph{Stopping criterion}\label{para:stopping-criterion}
To verify the stopping criterion,
the approximate accuracy is measured by the normalized residual
\[
	\nu_t=\nres(X_t)=
	\frac{\N{\op R(X_t)}}{\N{\op R(0)}}
=\frac{\N{C_t^{\T} C_t}}{\N{C^{\T}C}}
=\frac{\N{C_tC_t^{\T}}}{\N{CC^{\T}}}
,
\]
which 
is easy to compute,
because $CC^{\T}$ and $C_tC_t^{\T}$ are small $l\times l$ matrices.
Other norms like Frobenius norm can also be used.

\paragraph{Shifts selection strategy}\label{sssec:shifts}
As is discussed in \cref{sec:flexible-fixed-point-iteration}, 
the ideal shifts is generally impractical.
Motivated by our experience in solving NAREs \cite{guoL2026flexible}, we consider the \emph{Leja shift} strategy, in which the shifts are selected as the Leja points \cite{bagby1969interpolation} on the spectra of the projected matrix onto certain subspaces. 
In detail, whenever no shifts are available, we compute $\mathcal{S}:=\lambda(\operatorname{proj}_{\Pi_t}(\mathcal{H}_{X_t}))$ consisting of $2ql$ eigenvalues as the candidates of shifts where
$\Pi_t$ is the orthonormal base of the subspace
$\subspan\set{\Delta_{t-1;1},\dots,\Delta_{t-q;1}}$ (or equivalently the one spanned by the final $ql$ columns of $R_X^{\T}$ in \cref{alg:RADI:care})
for a prescribed integer $q$,
and
\[
	\operatorname{proj}_{\Pi_t}(\mathcal{H}_{X_t})=
		(I_2\otimes \Pi_t)^{\HH}
	\mathcal{H}_{X_t}(I_2\otimes \Pi_t)=\begin{bmatrix}
	\Pi_t^{\HH} A_t\Pi_t & -(\Pi_t^{\HH}B)J (\Pi_t^{\HH}B)^{\HH} \\
	-(C_t\Pi_t)^{\HH}(C_t\Pi_t)   & -(\Pi_t^{\HH} A_t\Pi_t)^{\HH}
\end{bmatrix},
\]
which is the associated Hamiltonian matrix of the projected CARE:  
$
 	\Pi_t^{\HH} A_t^{\HH}\Pi_t \breve{X}  + \breve{X}\Pi_t^{\HH} A_t\Pi_t  - \breve{X} (\Pi_t^{\HH}B)J (\Pi_t^{\HH}B)^{\HH}  \breve{X} +
(C_t\Pi_t)^{\HH}(C_t\Pi_t)=0.
$

Then the candidates are selected via a greedy procedure as Leja points, and used as shifts in subsequent iterations:
starting from $\alpha_0\in \mathbb{C}_-$ with minimal imaginary part, each subsequent $\alpha_t$ is selected such that
$\max_{\lambda\in \mathcal{S}\cap \mathbb{C}_-}\abs{\op C^{\alpha}_{t,t}(\lambda)}=\abs{\op C^{\alpha}_{t,t}(\alpha_t)}.$

Another shift strategy is the residual Hamiltonian shift \cite{bennerBKS2018radi}.
The shift is computed as follows:
determine all the eigenpairs $\left(\lambda,\begin{bmatrix}
	\breve{r}\\ \breve{q}
\end{bmatrix}\right)$ of $\operatorname{proj}_{\Pi_t}(\mathcal{H}_{X_t})$, the associated Hamiltonian matrix of the projected CARE,
and then select the eigenvalue $\lambda$ whose associated eigenvector satisfies that the corresponding $\N{\breve{q}}$ is the largest among all the eigenvectors.

The candidates generated at one stage can be used as the shifts in several subsequent iterations.
Nevertheless, it would be preferable to select only one candidate as the shift per iteration,
for the projected spectra would not provide accurate approximations, and the newly generated candidates are expected to be better as the projection is refined progressively.
On the other hand, this strategy brings in more computational costs that has to be balanced against its potential impact on convergence.

By the pair $(q, q')$ we denote the strategy where $2ql$ candidates are generated but only $q'$ of them 
are subsequently employed as shifts.

\paragraph{Real arithmetic with complex shifts}\label{sssec:real-arithmetics-with-complex-shifts}

It is  natural and beneficial to employ a complex shift $\alpha_t$ 
in the FFPI, as it would significantly accelerate convergence.
As in the shifted QR method for eigenvalue computation,
complex arithmetic can be completely avoided by using a complex shift $\alpha_t$ and its conjugate $\ol{\alpha_t}$ in two consecutive iterations.

Using the idea in the proof of \cref{thm:equivlence:ffp:defect:correction}, $X_{t+2}=X_t+\Delta_{t;2}$, and for a normalization factor $\Theta_2$,
\begin{align*}
	\begin{bmatrix}
		I \\ \Delta_{t;2}
	\end{bmatrix}
	&=(\mathcal{H}_{X_t}-\alpha_t I)^{-1}
(\mathcal{H}_{X_t}+\ol{\alpha_t}I)
(\mathcal{H}_{X_t}-\ol{\alpha_t} I)^{-1}
(\mathcal{H}_{X_t}+{\alpha_t}I)\begin{bmatrix}
	I \\ 0
\end{bmatrix}\Theta_2
\\&=(\mathcal{H}_{X_t}^2-2\Re(\alpha_t)\mathcal{H}_{X_t}+\abs{\alpha_t}^2 I)^{-1}
(\mathcal{H}_{X_t}^2+2\Re(\alpha_t)\mathcal{H}_{X_t}+\abs{\alpha_t}^2 I)
\begin{bmatrix}
	I \\ 0
\end{bmatrix}\Theta_2,
\end{align*}
indicating that $X_{t+2}$ is real as long as $X_t$ and $C_t$ are real. 

In detail, 
considering two consecutive iterations of the FFPI \cref{eq:flexible:fixed:point:dare:care} with shifts $\alpha_t$ and $\ol{\alpha_t}$ applied to  \cref{eq:incorp:care:X:t} with the initial $\Delta_{t;0}=0$,
by \cref{thm:flexible:fixed:point:dare:care} it holds that 
	\begin{equation}\label{eq:Delta:2}
		\Delta_{t;2} = X_{t+2} - X_t  = -2\Re(\alpha_t)V_{t;2}^{\HH} \left(I+ T_{t;2}(I_2\otimes J)T_{t;2}^{\HH}\right)^{-1}V_{t;2}, 
\end{equation}
where 
\begin{align*}
	V_{t;2} = \begin{bmatrix}
		\ol{V_{t;1}}
		\\
		Z_{t;2}(A_t - \alpha_t I)
	\end{bmatrix},  
	\qquad
	T_{t;2} = \begin{bmatrix}
		\ol{T_{t;1}} & 0 
		\\
		-2\Re(\alpha_t)Z_{t;2}B
		& T_{t;1}
	\end{bmatrix}. 
\end{align*}
Here as before $V_{t;1}=C_t(A_t+ {\alpha_t} I)^{-1}, T_{t;1}=V_{t;1}B$, while $Z_{t;2}:=C_t(A_t+\alpha_t I)^{-1}(A_t+\ol{\alpha_t} I)^{-1}$ is real.

Write $V_{t;1}=V_{\Re}+\ii V_{\Im}$ with real $V_{\Re}, V_{\Im}$.
Then
$Z_{t;2} (A_t+ \ol{\alpha_t} I)= V_{\Re}+\ii V_{\Im}$ implies
$Z_{t;2}=-\frac{1}{\Im(\alpha_t)}V_{\Im}$.  
Let $\inner{M}=\begin{bmatrix}
		\Re(M) & -\Im(M)\\
		\Im(M) & \Re(M)
	\end{bmatrix}$ for any matrix $M$.  
It then follows that
\begin{align*}
	V_{t;2}
	&=
 (\Psi \otimes I_l)\begin{bmatrix}
			V_{\Re} \\ V_{\Im}
		\end{bmatrix}
		\hspace{3.5em}= (\Psi \otimes I_l)\inner{V_{t;1}}(e_1\otimes I_l)
,\qquad e_1= \begin{bmatrix}
	1 \\ 0
\end{bmatrix}
,
		\\
		T_{t;2}&=I_2\otimes V_{\Re}B + \Theta\otimes V_{\Im}B
		=(\Psi \otimes I_l)\inner{T_{t;1}}(\Psi \otimes I_l)^{-1},
\end{align*}
where $\Psi = \begin{bmatrix}
		1 & -\ii \\ 1 & \ii + \frac{2\Re(\alpha_t)}{\Im(\alpha_t)}
	\end{bmatrix}, 
	\Theta = \begin{bmatrix}
		-\ii & 0 \\ \frac{2\Re(\alpha_t)}{\Im(\alpha_t)} & \ii
	\end{bmatrix}=\Psi\inner{\ii}\Psi^{-1}$.
Besides, $(\Psi^{\HH}\Psi)^{-1}=\begin{bmatrix}
		1-\frac{\Im(\alpha_t)^2}{2|\alpha_t|^2} & -\frac{\Re(\alpha_t)\Im(\alpha_t)}{2|\alpha_t|^2} \\
		-\frac{\Re(\alpha_t)\Im(\alpha_t)}{2|\alpha_t|^2} & \frac{\Im(\alpha_t)^2}{2|\alpha_t|^2}
	\end{bmatrix}$.
	Then substituting them into \cref{eq:Delta:2,eq:C:t} yields 
	\[
\Delta_{t;2} =  \begin{bmatrix}
	V_{\Re} \\ V_{\Im}
	\end{bmatrix}^{\T} \Upsilon_{t;2}^{-1} \begin{bmatrix}
	V_{\Re} \\ V_{\Im}
\end{bmatrix},\qquad
	C_{t+2} = C_t  + (e_1^{\T} \otimes I_l)\Upsilon_{t;2}^{-1}\begin{bmatrix}
		V_{\Re} \\ V_{\Im}
	\end{bmatrix} 
	,
	\]
 with 
$\Upsilon_{t;2} = \frac{1}{-2\Re(\alpha_t)}\left( (\Psi^{\HH}\Psi\otimes I_l)^{-1}
	+
	\inner{T_{t;1}}
	(\Psi^{\HH}\Psi \otimes J)^{-1}
	\inner{T_{t;1}}^{\T}\right)$. 

It remains to compute $V_{\Re},V_{\Im}$.
Since $V_{\Re} + \ii V_{\Im}=C_tA_{t,\alpha_t}^{-1}$,
similarly to \cref{eq:TV-in-SMWF},
\begin{align*}
	\inner{T_{t;1}}=\inner{C_t}\inner{A_{t,\alpha_t}}^{-1}\inner{B}
	&=\inner{C_t} \inner{A_{0,\alpha_t}}^{-1}\inner{B}\left(I+\inner{F_t}\inner{A_{0,\alpha_t}}^{-1}\inner{B}\right)^{-1}
	,
	\\
	\inner{V_{t;1}}=\inner{C_t}\inner{A_{t,\alpha_t}}^{-1}\hphantom{\inner{B}}
	&=\inner{C_t} \inner{A_{0,\alpha_t}}^{-1}-\inner{T_{t;1}}\inner{F_t}\inner{A_{0,\alpha_t}}^{-1}
	.
\end{align*}
The task becomes calculating $\inner{C_t} \inner{A_{0,\alpha_t}}^{-1}$ and $\inner{F_t}\inner{A_{0,\alpha_t}}^{-1}$.
According to the symmetry, only the upper blocks are necessary to be computed, namely
\begin{align*}
	\begin{bmatrix}
		V_{\Re}B & -V_{\Im}B
	\end{bmatrix}
	&=
	\begin{bmatrix}
		C_t& 0
	\end{bmatrix} \inner{A_{0,\alpha_t}}^{-1}\inner{B}\left(I+\inner{F_t}\inner{A_{0,\alpha_t}}^{-1}\inner{B}\right)^{-1},
	\\
	\begin{bmatrix}
		V_{\Re} & -V_{\Im}
	\end{bmatrix}
	&=
	\begin{bmatrix}
		C_t & 0
	\end{bmatrix}\inner{A_{0,\alpha_t}}^{-1}-\begin{bmatrix}
	V_{\Re}B & -V_{\Im}B
\end{bmatrix}\inner{F_t}\inner{A_{0,\alpha_t}}^{-1}
,
\end{align*}
and the linear equations to be solved are $\begin{bmatrix}
	C_t & 0 \\ F_t & 0
	\end{bmatrix}\inner{A_{0,\alpha_t}}^{-1}$.

On the other hand, if $A_t, C_t, B$, and $\Pi_t$ are real, then the projected spectra (and hence the generalized Leja points) are closed under complex conjugation. 
Therefore, using $\alpha_t$ and its conjugate $\ol{\alpha_t}$ in two consecutive iterations does not violate our shift strategy.

\bigskip\noindent
Taking all the above considerations into account, we propose a practical method for indefinite CAREs, summarized in \cref{alg:RADI:care}.

\begin{algorithm}[!ht]
	\caption{An RADI-type method for CARE \cref{eq:care}}\label{alg:RADI:care}
	\small
	\begin{algorithmic}[1]
		\REQUIRE $A,J,B,C$ and a strategy to generate shifts.
		\STATE $ F =0_{m\times n}, M=I_n$, 
		$ R_X  =[\;]$, $\nu_0=\N{C}
		^2$.
		\WHILE{$\N{C}
		^2>\nu_0\varepsilon $ (stopping criterion)}
		\STATE Generate a proper shift $\alpha$.
		\IF{$\alpha\notin \mathbb{R}$ and complex arithmetic to be avoided}
		\STATE $\begin{bmatrix}
			V_{\Re} & -V _{\Im}\\
			W_{\Re}& -W_{\Im}\\
		\end{bmatrix}=\begin{bmatrix}
	C & 0 \\  F  & 0
		\end{bmatrix}\begin{bmatrix}
		A+\Re(\alpha) M & - \Im(\alpha) M\\
		\Im(\alpha) M & A+\Re(\alpha) M
	\end{bmatrix}^{-1}$.
	\STATE $\begin{bmatrix}
	T_{\Re} & -T_{\Im} \\
		\end{bmatrix}=\begin{bmatrix}
		V_{\Re}B &
			-V _{\Im}B
			\end{bmatrix}\left(I_{2m}+\begin{bmatrix}
		W_{\Re}B& -W_{\Im}B\\
		W_{\Im}B&  W_{\Re}B
		\end{bmatrix}\right)^{-1}$. 
		\STATE (Cholesky factorization) $R_\Upsilon^{\T} R_\Upsilon=
		\Psi\otimes I_l+\begin{bmatrix}
			T_{\Re} & -T_{\Im} \\ T_{\Im} & T_{\Re}
		\end{bmatrix}\Psi\otimes J\begin{bmatrix}
			T_{\Re} & -T_{\Im} \\ T_{\Im} & T_{\Re}
		\end{bmatrix}^{\T}
$,\\ where $\Psi= \dfrac{1}{-4|\alpha|^2\Re(\alpha)}\begin{bmatrix}
		2|\alpha|^2-{\Im(\alpha)^2} & -{\Re(\alpha)\Im(\alpha)} \\
		-{\Re(\alpha)\Im(\alpha)} & {\Im(\alpha)^2}
	\end{bmatrix}$.
		\STATE $R_\Delta  = R_\Upsilon^{-\T}\left(\begin{bmatrix}
				V_{\Re}\\
				V_{\Im}
		\end{bmatrix}-\begin{bmatrix}
		T_{\Re}& -T_{\Im}\\
		T_{\Im}& T_{\Re}
		\end{bmatrix}\begin{bmatrix}
		W_{\Re}\\
			W_{\Im}
		\end{bmatrix}\right), R_X  \leftarrow\begin{bmatrix}
			 R_X   \\ R_\Delta  
	\end{bmatrix}$.
		\STATE $
		\begin{bmatrix}
			C\\ F 
		\end{bmatrix}\leftarrow \begin{bmatrix}
			C\\ F 
		\end{bmatrix}-
			\begin{bmatrix}
				I_l & 0 \\
			JT_{\Re}^{\T} & JT_{\Im}^{\T}
			\end{bmatrix}R_\Upsilon^{-1}R_\Delta M
			$.
		\ELSE
		\STATE $\begin{bmatrix}
			V \\ W 
		\end{bmatrix}=\begin{bmatrix}
		C \\  F 
		\end{bmatrix}(A+\alpha M)^{-1}$.
		\STATE $T=VB(I_m+W B)^{-1}$. 
		\STATE (Cholesky factorization) $R_\Upsilon^{\T} R_\Upsilon=
		\frac{1}{-2\alpha}(I_l+TJT^{\T})$.
		\STATE $R_\Delta  = R_\Upsilon^{-\T}(V-TW ), R_X  \leftarrow\begin{bmatrix}
			 R_X   \\ R_\Delta  
	\end{bmatrix}$.
		\STATE $
		\begin{bmatrix}
			C\\ F 
		\end{bmatrix}\leftarrow \begin{bmatrix}
			C\\ F 
		\end{bmatrix}-\begin{bmatrix}
			I_l \\ JT^{\T}
		\end{bmatrix}R_\Upsilon^{-1}R_\Delta M
			$.
		\ENDIF
		\ENDWHILE
		\ENSURE $ R_X  $ satisfying $X_\star\approx  R_X^{\T} R_X  $.
	\end{algorithmic}
\end{algorithm}

\paragraph{Generalized CARE}\label{para:generalized-care}
The preceding discussion can be extended, with minor modifications, to the generalized CARE
\begin{equation}\label{eq:generalized-care}
	A^{\T}XM +  M^{\T}XA +C^{\T}C - M^{\T}XBJB^{\T}XM=0,
\end{equation}
which reduces to an (ordinary) CARE if $M$ are nonsingular:
\[
{A'}^{\T}X +  XA' +{C'}^{\T}C' - XBJB^{\T}X=0,
\]
where $A'=AM^{-1}, C'=CM^{-1}$.
In the algorithm the inverse of $M$ is not necessary after proper adjustments.
Specifically, \Cref{alg:RADI:care} can also be
applied to the generalized CARE by replacing $M=I_n$ in Line~1 with the given $M$.

\paragraph{Projected CARE}\label{para:projected-care}
In some practical scenarios, a special form of generalized CARE, named projected CARE, is considered \cite{bennerHW2023lowrank,bennerHW2022robust}:
\[
	\Pi^{\T}A^{\T}\Pi XM +  M^{\T}X\Pi^{\T} A\Pi +\Pi^{\T} C^{\T}C\Pi - M^{\T}XBJB^{\T}XM=0,
\]
where $M=M^{\T}\succ0$, and $\Pi = I-M^{-1}P(P^{\T}M^{-1}P)^{-1}P^{\T}$ for some $P\in \mathbb{R}^{n\times p}$.
Clearly \cref{alg:RADI:care} can be applied, with an substitution $A\leftarrow \Pi^{\T}A\Pi,C\leftarrow C\Pi$.
However, explicitly forming $\Pi^{\T}A\Pi$ (and $C\Pi$) is undesirable due to the large size of $\Pi$.

Following the techniques developed in \cite{bennerHW2022robust,bennerHW2023lowrank},
the linear system in Line~11 can be solved through a slightly larger one instead:
\[
	\begin{bmatrix}
		V\\ W
	\end{bmatrix}(\Pi^{\T} A\Pi+\alpha M)=\begin{bmatrix}
		C\Pi \\ F\Pi
	\end{bmatrix}
	\Leftrightarrow \begin{bmatrix}
		V & * \\ W & *
	\end{bmatrix}\begin{bmatrix}
		A+\alpha M & P \\ P^{\T} & 0
	\end{bmatrix}=\begin{bmatrix}
	C & 0\\ F & 0
	\end{bmatrix}
	.
\]
Similarly the one in Line~5 can be solved through
\[
		\begin{bmatrix}
			V_{\Re} & -V _{\Im}& * & *\\
			W_{\Re}& -W_{\Im} & *& *\\
		\end{bmatrix}\begin{bmatrix}
		A+\Re(\alpha) M & - \Im(\alpha) M & P &\\
		\Im(\alpha) M & A+\Re(\alpha) M & & P\\
		P^{\T}& & & \\
		& P^{\T} & & \\
	\end{bmatrix}=\begin{bmatrix}
	C & 0 & 0 & 0\\  F & 0 & 0 & 0
		\end{bmatrix}.
\]
Other steps remain unchanged.

\section{Numerical experiments}\label{sec:numerical-experiments-and-discussions}

We present numerical results for two examples, ``rail'' and ``cylinderwake'', taken from \cite{bennerHW2023lowrank}, to illustrate the performance of \cref{alg:RADI:care}.
The original data provided in \cite{werner20code:misc} is used.
All experiments were conducted in MATLAB 2023b under the Windows 11 Professional 64-bit operating system on a PC with an Intel Core i7-11370H processor at 3.30GHz and 32GB RAM. 

As is stated in the introduction, the low-rank Riccati iteration (LRRI) proposed in \cite{bennerHW2023lowrank} is the only existing method for solving large-scale sparse indefinite CAREs.
This method iteratively solves
\[
	A^{\T}\Delta_{k+1} +  \Delta_{k+1}A +C^{\T}C - \Delta_{k+1}B_2B_2^{\T}\Delta_{k+1}+\op R(X_k)=0
\]
by the RADI method, and then updates $ X_{k+1}=X_k+\Delta_{k+1}$.

To facilitate comparison with the results reported in \cite{bennerHW2023lowrank},
the stopping criteria are set as: the iteration count $t\ge 1000$, or $\nu_t < 10^{-12}$, or $\nu_t \ge 10^{12}$, or NaN values are encountered during computation, or Cholesky factorizations in Line~7 or Line~13 fail.

\Cref{tab:results-rail} summarizes the main performance indicators for each experiment, including the iteration count $t$, the numerical rank $\rank(X_t)$ (computed by the MATLAB command \texttt{rank}), the normalized residual $\nu_t=\nres(X_t)$ measuring the accuracy, and the running time in seconds.
Particularly a ``c'' appended to a row indicates the failure on Cholesky factorizations in Line~7 or Line~13.

\begin{figure}[!ht]
	\centering
	\subfloat[Rail]
	{\includegraphics[width=0.98\textwidth]{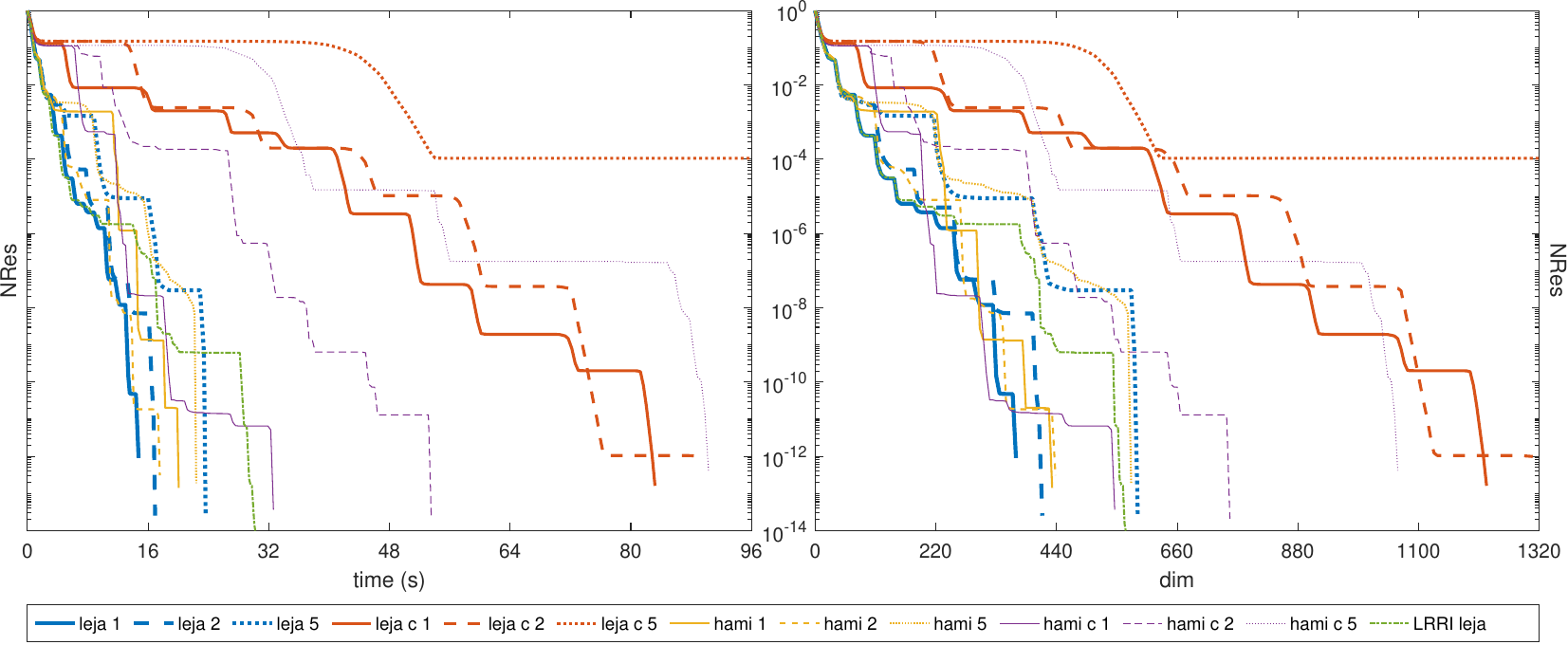}}

	\subfloat[Cylinderwake]
	{\includegraphics[width=0.98\textwidth]{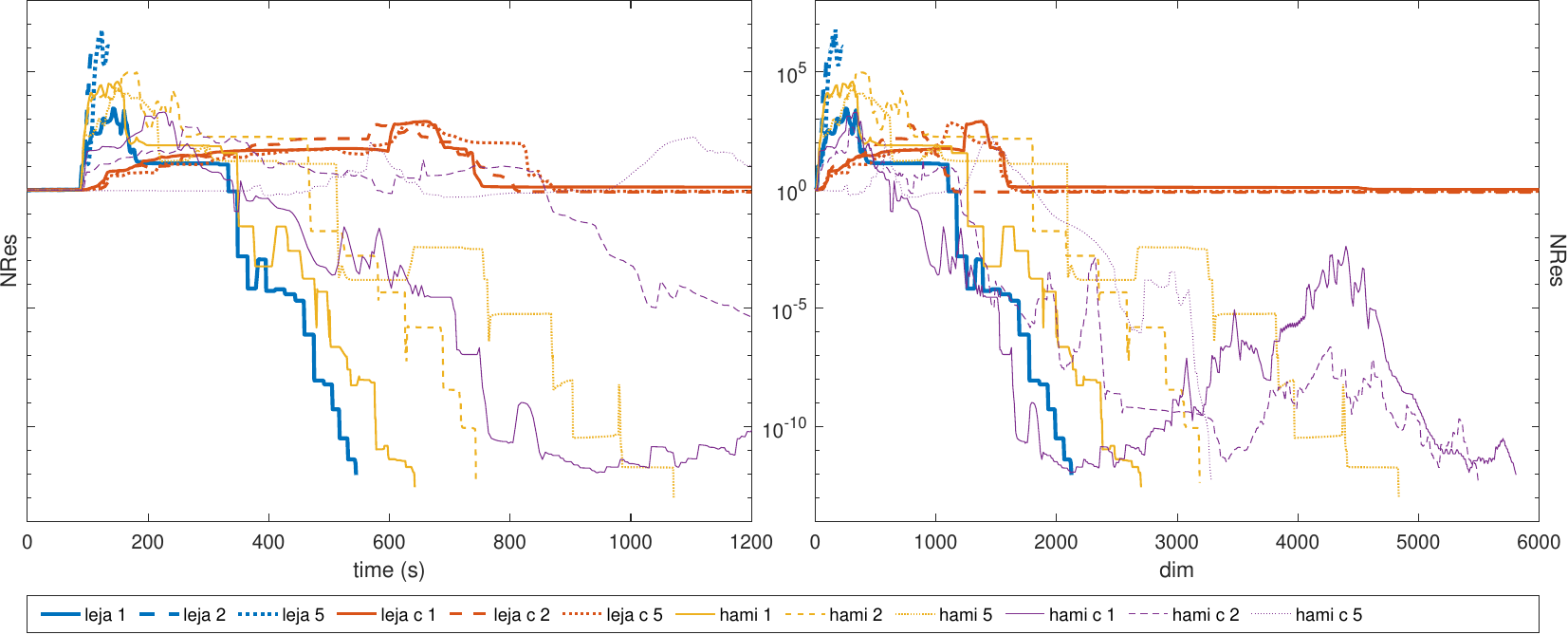}}

	\subfloat[Cylinderwake, noproj]
	{\includegraphics[width=0.98\textwidth]{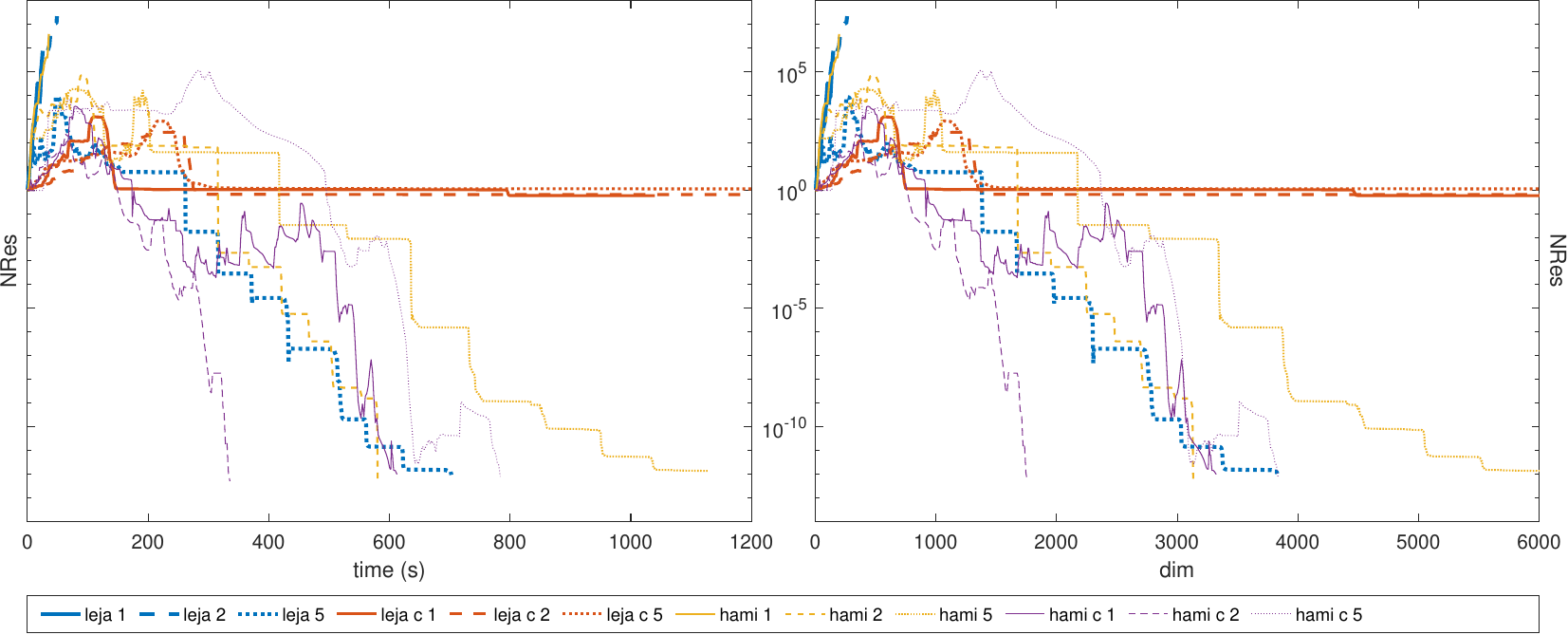}}
\caption{Convergence behavior}
	\label{fig:results}
\end{figure}

\Cref{fig:results} illustrates the convergence behavior in terms of both time vs.\ accuracy ($\nu$) and the number of rows of $R_X$ ($tl$) vs.\ accuracy.
For clarity, some curves are truncated to enhance the visibility of those convergent curves.

For each example, we test four types of shift strategies, discussed in \cref{sssec:shifts}:
\begin{enumerate}
	\item ``leja 1/2/5'': the generalized Leja shifts with the prescribed $q=1,2,5$ respectively, computed once for multiple iterations (one shift per iteration, and recomputed when all shifts are used).
	\item ``leja c 1/2/5'': the generalized Leja shifts with the prescribed $q=1,2,5$ respectively, recomputed at every iteration.
	\item ``hami 1/2/5'': the residual Hamiltonian shifts with the prescribed $q=1,2,5$ respectively, computed once for multiple iterations.
	\item ``hami c 1/2/5'': the residual Hamiltonian shifts with the prescribed $q=1,2,5$ respectively, recomputed at every iteration. 
\end{enumerate}
Note that ``hami c *'' is one of the default choices
of the package M-M.E.S.S.\ version~2.1 \cite{SaaKB21-mmess-2.1} for RADI applied to classical CAREs.

The last two rows in \cref{tab:results-rail} report some additional results:
\begin{enumerate}[start=5]
	\item ``LRRI \cite{bennerHW2023lowrank}'': the data is generated by running the code from \cite{werner20code:misc} in our computational environment;
		the rank is also reported by the original code, which computes it in a way different from the MATLAB command \texttt{rank} and hence it is enclosed in parentheses.
		\item ``LRRI leja'': LRRI is implemented with ``leja 1'' shift in our code.
\end{enumerate}

\begin{table}[!ht]
	\centering
\caption{Performance}
	\label{tab:results-rail}
	\begin{tabular}{@{}c@{\,}}
		\hline
\\\hline
		shift \\ \hline
 leja 1   \\
 leja 2   \\
 leja 5   \\
 leja c 1 \\
 leja c 2 \\
 leja c 5 \\
 hami 1   \\
 hami 2   \\
 hami 5   \\
 hami c 1 \\
 hami c 2 \\
 hami c 5 \\
 \hline
 LRRI \cite{bennerHW2023lowrank} \\
 LRRI leja\\
\hline
	\end{tabular}
	\hspace*{-2mm}
	\begin{tabular}{|@{\,}r@{\;}c@{\;}r@{\;\,}l@{\,}}
		\hline
	\multicolumn{4}{|l}{Rail}  \\ \hline
ite & rank & time & $\nres$ \\\hline
 61   & 296   & 15.1  & 9.0e$-$13 \\ 
 69   & 317   & 16.6  & 2.5e$-$14 \\ 
 98   & 328   & 22.8  & 2.6e$-$14 \\ 
 204  & 329   & 80.5  & 1.6e$-$13 \\ 
 218  & 328   & 89.0  & 9.9e$-$13 \\ 
 1001 & 315   & 540.8 & 1.1e$-$04 \\ 
 72   & 300   & 19.9  & 1.4e$-$13 \\ 
 73   & 315   & 17.3  & 3.1e$-$13 \\ 
 96   & 327   & 22.1  & 1.9e$-$13 \\ 
 91   & 328   & 34.4  & 3.7e$-$14 \\ 
 126  & 327   & 52.4  & 2.1e$-$14 \\ 
 177  & 327   & 90.9  & 4.1e$-$13 \\ 
 \hline
 182  & (169) & 39.0  & 9.8e$-$11 \\ 
 109  & 296   & 40.3  & 7.5e$-$21 \\ 
\hline
	\end{tabular}
	\hspace*{-2mm}
	\begin{tabular}{|@{\,}r@{\;}r@{\;\;}r@{\;\,}l@{\,}}
		\hline
	\multicolumn{4}{|l}{Cylinerwake}  \\ \hline
ite & rank & time & $\nres$ \\\hline
 364  & 1006 & 544.8  & 8.9e$-$13   \\
 19   & 114  & 111.0  & 9.0e$+$05\;c \\
 38   & 227  & 139.0  & 1.1e$+$06\;c \\
 1000 & 1015 & 2443.7 & 1.1e$+$00   \\
 1001 & 914  & 3915.6 & 8.0e$-$01   \\
 1001 & 843  & 3280.5 & 8.7e$-$01   \\
 450  & 963  & 642.0  & 2.7e$-$13   \\
 531  & 1016 & 743.3  & 4.2e$-$13   \\
 606  & 1112 & 1071.2 & 9.5e$-$14   \\
 968  & 1088 & 2362.8 & 9.1e$-$13   \\
 916  & 1207 & 3546.0 & 3.8e$-$13   \\
 547  & 1120 & 2299.5 & 5.2e$-$13   \\
 \hline
 1586 & (418\makebox[0pt]{\;)} & 1389.6 & 1.6e$-$03   \\
         \\
\hline
	\end{tabular}
	\hspace*{-2mm}
	\begin{tabular}{|@{\,}r@{\;}r@{\;}r@{\;\,}l@{\,}}
		\hline
	\multicolumn{4}{|l}{Cylinerwake, noproj}  \\ \hline
ite & rank & time & $\nres$ \\\hline
 25    & 140   & 25.3   & 7.7e$+$05\;c \\
 44    & 235   & 48.8   & 2.2e$+$07\;c \\
 639   & 1046  & 702.6  & 9.1e$-$13   \\
 1002  & 1014  & 1039.9 & 5.8e$-$01   \\
 1001  & 917   & 1229.2 & 6.4e$-$01   \\
 1002  & 971   & 1243.4 & 1.1e$+$00   \\
 33    & 168   & 35.5   & 4.0e$+$06\;c \\
 522   & 1007  & 580.4  & 5.7e$-$13   \\
 1001  & 1048  & 1128.0 & 1.3e$-$12   \\
 556   & 1192  & 612.5  & 9.6e$-$13   \\
 293   & 1007  & 335.5  & 4.9e$-$13   \\
 639   & 1231  & 783.7  & 7.7e$-$13   \\
 \hline
 \\
 \\
\hline
	\end{tabular}
\end{table}

\begin{example}[Rail]\label{eg:rail}
This example is a steel profile cooling model from the Oberwolfach Model Reduction Benchmark Collection, available at MORwiki \cite{morwiki_steel}.
The data include ${A}\prec 0, {E}\succ 0, {B},{C}$ with $n=79841,\nnz({A})=553921,l=6,m_1=3,m_2=4$ and $J=\diag(-\gamma^{-2}I_3,I_4)$ with $\gamma=2$.
	This is a generalized CARE, so we set $M={E}$ instead of $I$ in \cref{alg:RADI:care}. 
	Since $A\prec 0,E\succ0$, the system is stable. 

	The property is good in the sense that $A$ is symmetric negative definite, and the algorithm exhibits good convergence behavior.
	Among the tested strategies, ``leja 1'' performs best, which gains about 258\% speed-up against LRRI.

Notably, several strategies exhibit plateaus during the iteration.
This behavior has the same explanation as that in the experiments for classical CAREs.
The property of the problem is sufficiently good that, whenever the projected eigenvalue problem is solved to generate new shift candidates, the smallest few eigenvalues are nearly identical to those obtained in the previous computation.
Consequently, the resulting shifts lack sufficient variation, which slows down convergence.
\end{example}

\begin{example}[Cylinerwake]\label{eg:cylinerwake}
This example concerns a laminar flow in a wake with a cylinder obstacle at Reynolds number 60 \cite{bennerHW2022robust}.
The data include $A, {B},{C},P,{E}\succ 0 $ with $n=41718,\nnz({A})=944564,p=5418,l=6,m_1=1,m_2=1$ and $J=\diag(-\gamma^{-2},1)$ with $\gamma=50$.
This is a projected CARE and $M=E$ is set.
Here $A$ is not stable but the required assumptions are satisfied.

Apart from the techniques mentioned in \cref{para:projected-care}, the shifts are obtained from the eigenvalues of a small Hamiltonian matrix associated with a CARE projected onto a subspace spanned by the final rows of $R_X$.
Hence, to implement the shift strategies exactly, we have to make two projections: one induced by $P$ and the other associated with $R_X$. 
Since $P$ has many columns, the former projection may result in a lot of calculations.
At least we need to express $\Pi=I-P_LP^{\T}$ where $P_L=M^{-1}P(P^{\T}M^{-1}P)^{-1}$ has to be computed explicitly.

To reduce the computational cost, one may instead attempt to compute the shifts directly, without accounting for the projection induced by $P$.
This approximation introduces a bias into the shift-selection process and may therefore slow down convergence.
To investigate its effect, we conduct two groups of experiments, one with the projection taken into account and the other without it.
The latter group is labeled ``Cylinderwake, noproj''.
It should be emphasized that only the shift selection process is different in this group.

Since the property is not good in the sense that $A$ is not stable, the convergence is not as good as \cref{eg:rail}.
``LRRI leja'' does not converge due to the difficulty to find a stabilizing initial approximation with a positive semidefinite residual.
The LRRI in \cite{bennerHW2023lowrank} converges because it employs the Newton-ADI method instead to seek such an initial approximation, but still terminates at poor accuracy with normalized residual $1.6\times10^{-3}$ after 1389.6s calculation.
By contrast, our RADI-type method attains the prescribed accuracy $\nu_t<10^{-12}$.
The fastest tests are ``hami c 2 noproj'' in 335.5s and ``leja 1'' in 544.8s.

Several further observations can be made:
1) none of the ``leja c *'' strategies converges;
2) only ``leja 5 noproj'' and ``leja 1'' converge in this type of strategies;
3) The ``hami'' strategies are not as sensitive as ``leja'', and all of them converge except ``hami 1 noproj'';
4) the setting ``noproj'' substantially accelerates convergence for the ``hami'' strategies.
These observations suggest that the ``noproj'' setting is a promising option for projected CAREs.
\end{example}

The above experiments suggest using the ``leja 1'' strategy for indefinite CAREs, in contrast to the ``leja c 1'' strategy used for classical CAREs.
For projected CAREs, when the ``noproj'' setting is adopted, ``hami c *'' are recommended.

\section{Conclusion}\label{sec:concluding-remarks}
We have developed a shift-involved fixed-point iteration for solving large-scale indefinite continuous-time algebraic Riccati equations (CAREs). Under ordinary assumptions, the proposed iteration generates a monotonically nondecreasing sequence that converges to the unique stabilizing solution. By exploiting the low-rank structure of the problem and incorporating multiple shifts into the iteration, we have further derived an efficient RADI-type method,
in which the use of flexible shift strategies allows the shifts to be adapted to the evolving iterates, thereby improving its convergence behavior.
Numerical experiments on two benchmark problems demonstrate the effectiveness and efficiency of the proposed approach. In particular, the method achieves high accuracy with relatively low computational costs.

\section*{Acknowledgements}

During the preparation of this work the authors used ChatGPT Free to improve readability.
After that the authors reviewed and edited the content as needed and take full responsibility for the content of the publication.

The authors declared that they have no conflicts of interest to this work.

{\small
	\bibliographystyle{siamplain}
\bibliography{fastHinfiniteControlCARE-min}
}

\end{document}